\documentclass[11pt,a4paper]{article}
\usepackage[margin=30mm,top=24mm,bottom=23mm,headheight=15pt,headsep=13pt]{geometry}
\usepackage[utf8]{inputenc}
\DeclareTextSymbolDefault{\textsection}{OMS}
\usepackage{amsmath,amssymb,mathtools,amsthm}
\usepackage{fancyhdr,xcolor}
\usepackage[unicode,hidelinks,bookmarksnumbered=true]{hyperref}
\hypersetup{pdftitle={The boundary conjecture for Alexandrov spaces},
  pdfdisplaydoctitle=true}
\newcommand{\runningcaps}{\scshape}
\allowdisplaybreaks[2]
\newtheoremstyle{statement}{7pt}{7pt}{\itshape}{}{\bfseries}{.}{.45em}{}
\theoremstyle{statement}
\newcommand{\statementmark}[2]{%
  \leavevmode\llap{\raisebox{1.12\baselineskip}[0pt][0pt]{\pdfbookmark[2]{#1}{#2}}%
  \phantom{\normalfont\bfseries #1.\hspace{.45em}}}}%
\newtheorem*{thm}{Theorem}
\newtheorem*{lem}{Main Lemma}
\newtheorem*{contact}{Contact Lemma}
\newcommand{\step}[1]{\par\medskip\noindent\textit{#1.}\enspace}
\newcommand{\R}{\mathbb R}
\newcommand{\CBB}{\mathrm{CBB}}
\newcommand{\eps}{\varepsilon}

\newcommand{\arx}[1]{\href{https://arxiv.org/abs/#1}{arXiv:#1}}

\newcommand{\sn}{\operatorname{sn}_{\kappa}}
\newcommand{\cs}{\operatorname{cs}_{\kappa}}
\newcommand{\ct}{\operatorname{ct}_{\kappa}}
\begin{document}
\thispagestyle{plain}
\begin{center}
{\Large\bfseries The boundary conjecture for Alexandrov spaces\par}
\smallskip
{\large Nina Lebedeva\par}
\end{center}
\begin{abstract}
\leftskip=-1.55em\relax
\rightskip=-1.55em plus 4.8em\relax
\noindent
We prove that each boundary component of a complete $n$-dimensional
Alexandrov space ($n\ge 3$) inherits the ambient lower curvature bound
in its intrinsic metric. The proof is based on a second variation
estimate for broken geodesics.
\end{abstract}
\medskip

\pdfbookmark[1]{Introduction}{intro}\markboth{Introduction}{}

We prove one of the central conjectures in Alexandrov geometry, posed by
Yuri Burago, Mikhail Gromov, and Grigori Perelman~\cite[\S\,13.4, Question~1]{BGP}.

\begin{thm}\statementmark{Theorem}{th:main}%
Let $\kappa\in\R$ and let $P$ be a complete finite-dimensional Alexandrov space
of curvature $\ge\kappa$ with $\dim P\ge3$. Then each component of the boundary
of $P$, equipped with its intrinsic metric, is a complete Alexandrov space
of curvature $\ge\kappa$.
\end{thm}

For convex surfaces in $\R^3$ this is a classical theorem of
A.\,D.~Alexandrov~\cite{AlSurf}. For convex hypersurfaces in Riemannian
manifolds, Sergei Buyalo~\cite{Buyalo} proved the existence of a local lower
curvature bound. Stephanie Alexander, Vitali Kapovitch, and Anton
Petrunin~\cite{AKPconv} obtained the sharp bound.

The same bound was obtained in~\cite{Leb} for the boundaries of compact
full-dimensional convex bodies in smoothable Alexandrov spaces, that is,
noncollapsed limits of Riemannian manifolds with the same lower bound
on sectional curvature.

Karsten Grove, Adam Moreno, and Peter Petersen~\cite{GMP} proved the conjecture
for orbit spaces and, more generally, for leaf spaces of singular Riemannian
foliations with closed leaves on closed manifolds. Grove and
Petersen~\cite{GP} extended this result to images of Riemannian manifolds
under submetries.

The polyhedral case was proved in~\cite{LV}.

\pdfbookmark[2]{Idea of the proof}{intro.idea}
\step{Idea of the proof}
Let $P$ be a convex body in Euclidean space. Many proofs of the theorem
are known in this case. We give one that carries over to Alexandrov spaces.

Let $B(t)$ be a unit-speed minimizing geodesic in the boundary of $P$,
and let $Y$ be a point on the boundary. Denote by $r(t)$ the distance
from $B(t)$ to $Y$ measured along the boundary. We want to prove that
$(r^2)''\le2$ in the sense of distributions.

We approximate $2r(t)$, twice the intrinsic distance, by the minimum
of a functional on broken geodesics. There have been earlier attempts
to prove the boundary conjecture by varying broken geodesics. One such
approach was to minimize the sum of the squares of the segment lengths
with all vertices constrained to lie on the boundary. The estimates,
however, required control over the change in the normal from one vertex
to the next, and no such control is available. The following functional
allows us to get around this difficulty by using a special class of
variations. By adding one scalar coordinate to the variation vector,
we construct an analogue of parallel transport that allows us to estimate
the second variation without controlling the change in the normals.

\step{The functional}
Let $f$ denote the distance to the boundary. Suppose that $r(t)>0$.
For an absolutely continuous path $x\colon[0,S]\to P$ from $B(t)$ to $Y$,
consider the action
$$
 \int_0^S\bigl(|\dot x|^2+K^2 f(x)^2+1\bigr)\,ds.
$$
The term $K^2f(x)^2$ penalizes departure from the boundary. The total
time $S$ is free. For a path of length $\ell$ on the boundary, constant
speed minimizes the action for a given traversal time. Minimizing over
time gives
$$
 \min_{S>0}\left(\frac{\ell^2}{S}+S\right)=2\ell.
$$
As $K\to\infty$, the penalty forces minimizing paths towards the boundary,
and the minimum of the action tends to $2r(t)$.

Fix an interior point $O$ and consider a broken geodesic $z,x_0,\ldots,x_m$
in $P$. Let the initial chord $zx_0$ take time $\tau$ and the segment
$x_{i-1}x_i$ take time $h_i$. For fixed $t$ and $m$, the functional
to be minimized over the vertices and traversal times is
$$
\begin{aligned}
 E={}&K\bigl(|B(t)z|^2+|x_mY|^2\bigr)+b|Oz|^2
             +\frac{|zx_0|^2}{\tau}+c\tau+S\\
 &+\sum_{i=0}^{m-1}\left(\frac{|x_ix_{i+1}|^2}{h_{i+1}}+h_{i+1}H_i^2\right)
             +\sqrt m\sum_{j=1}^m h_j^2,\\[3pt]
 &H_i=Kf(x_i),\qquad T=\sum_{j=1}^m h_j,\qquad S=\tau+T .
\end{aligned}
$$
The first term ties the endpoints
to the prescribed points, the second
pulls the initial point slightly inwards, and the last tends to equalize
the traversal times of the segments. On the initial chord we replace
the penalty for leaving the boundary by a small extra charge $c\tau$.

Consider a closed interval on which $r>0$ and rescale so that $r<1/2$.
For small $b>0$, set
$$
 c=\left(\frac{bf(O)}4\right)^2,\qquad
 \frac1m\le\tau\le\eps\le b,\qquad
 \frac{\min r}{4m}\le h_j\le\frac1m .
$$
Suppose that $\tau<\eps$. For fixed large $K$ and sufficiently large $m$,
the extra charge for the chord and the pull towards $O$ allow us to vary
$\tau$ in both directions and to bound all the $H_i$ away from zero.

\step{The variation}
Fix a minimizing broken geodesic. For each segment after the initial chord,
we aim to preserve, to first order, the product of its traversal time and
the depth of its initial point, that is, to achieve $\delta(h_{i+1}H_i)=0$. Under this
condition, if we vary the vertices and times linearly, the concavity of $f$
ensures that the contribution of the penalty $h_{i+1}H_i^2$ to the second
variation is nonpositive.

Let $e=B'(t)$ and let $p_i$ be the incoming velocity at $x_i$.
Write $e=\chi p_0+X_0$, where $X_0\perp p_0$.
We account for the longitudinal component by varying the total time
so that $\delta S=-\chi$. It remains to transport the transverse
component $X_0$ while gradually reducing it to zero.

\step{Parallel transport}
Let $\hat s_i$ be the arrival time at $x_i$, with the time at the
endpoint set to zero, and put $\theta_i=-\hat s_i/T$.
Let $\nu_i$ be the unit normal pointing from a nearest boundary point
to $x_i$. Define the field $X_i$, its additional coordinate $d_i$,
and the variation itself by
$$
\begin{aligned}
 M_i(X,d)&=(d\nu_i,\langle\nu_i,X\rangle),\\
 (\theta_iX_{i+1},d_{i+1})&=\exp(Kh_{i+1}M_i)(\theta_iX_i,d_i)
                                &&(0\le i<m),\\
 d_m&=0,\qquad \delta t=1,\qquad \delta z=e,\\
 \delta \hat s_i&=-d_i/H_i,\qquad\delta x_i=\theta_iX_i+p_i\,\delta \hat s_i
                                &&(0\le i\le m).
\end{aligned}
$$
The transport is a Lorentz boost in the plane spanned by the normal
and the additional axis. The same factor $\theta_i$ occurs on both sides
of the second equality. Thus the increment $X_{i+1}-X_i$ is normal.
This is the discrete analogue of the fact that the ambient derivative
of a parallel field along a curve on a smooth surface is normal. We do not require
the vector itself to be tangent.

By the equilibrium equations, the same boost transports the pair
$(p_i,H_i)$ up to a small error. To $(\theta_iX_i,d_i)$
we add $\delta \hat s_i(p_i,H_i)$ to obtain $(\delta x_i,0)$. This preserves the product
$h_{i+1}H_i$ to first order up to an error that vanishes as the mesh
tends to zero.

The boost preserves the squared length of the vector minus the square
of the additional coordinate. Divide the resulting
identities by $\theta_i$ and sum. Since $d_m=0$, the time average of
the squared lengths of $X_1,\ldots,X_m$ is at most $|X_0|^2$.
In the limit the variation costs no more than a parallel field in
Euclidean space scaled by a factor that decreases linearly to zero.

\step{Passage to the limit}
Let $m$ tend to infinity and then let $K$ tend to infinity. In the limit the entire path
except for the chord lies on the boundary. Let a smooth function $2u(t)$
touch the limiting cost from below, excluding contact at the endpoints
of the interval and at $\tau=\eps$. At some point of contact we obtain,
up to an error of $O(b)$,
$$
 uu''\le |X_0|^2=1-(u')^2.
$$
Hence $(u^2)''\le2+O(b)$.

For each fixed $B(t)$, taking an initial chord increases the cost
once $\eps$ is sufficiently small. The saving from cutting the corner is of smaller order than the
time spent on the chord, whereas the extra charge is proportional to
that time. Thus the limiting cost is $2r(t)+b|OB(t)|^2$. The choice of
$\eps$ depends on the point. A countable set of values of $\eps$ and
a first-order estimate in the tangent cone to the boundary allow us to
extend the comparison to the entire minimizing geodesic. It remains to
let $b$ tend to zero.

For $\kappa\ne0$, we apply the model sine function to $f$ and use a transverse
Jacobi field in the model space in place of linear interpolation.

G.~Perelman and A.~Petrunin had already tried to apply the variational
method from their proof of the generalized Liberman
theorem~\cite[proof of Theorem~5.2]{PP} to the boundary conjecture.
They encountered the difficulty with normals described above
(A.~Petrunin, personal communication). In the same paper~\cite[\S\,6.1]{PP}
they asked whether the intrinsic metric of a primitive extremal subset
has curvature bounded below.

\pdfbookmark[2]{Structure of the proof}{intro.structure}
\step{Structure of the proof}
In \S\,\ref{sec:1} we use induction on dimension to reduce the theorem
to a local comparison for intrinsic distances on the boundary
(the \hyperlink{lem:side.2}{Main Lemma}). In \S\,\ref{sec:2} we carry out
the passage to the limit outlined above and reduce the Main Lemma to a
bound on the second derivative at a point of contact
(the \hyperlink{prop:touch.2}{Contact Lemma}). We prove the latter in
\S\S\,\ref{sec:3}--\ref{sec:8}. In \S\S\,\ref{sec:3}--\ref{sec:4} we study
the minimizing broken geodesic. In \S\S\,\ref{sec:5}--\ref{sec:6} we justify
the second variation and estimate the contribution of a single segment.
In \S\,\ref{sec:7} we construct an analogue of parallel transport and
choose the variation. In \S\,\ref{sec:8} we sum the estimates and return
to the point of contact.

\section{Reduction to local comparison}\label{sec:1}

{\rightskip=0pt plus 0.6em\relax
Let $\CBB(\kappa)$ denote the class of finite-dimensional Alexandrov spaces
of curvature $\ge\kappa$. Write $d$ for the distance in $P$ and $d_F$ for
the intrinsic distance on each component of the boundary $F=\partial P$.\par}

By rescaling we may assume that $\kappa=-1,0,1$. Set
$\operatorname{sn}_\kappa s=\sinh s,s,\sin s$, respectively,
$\cs=\sn'$, $\ct=\cs/\sn$, and
$\operatorname{md}_\kappa(s)=\int_0^s\sn x\,dx$.

\begin{lem}\statementmark{Main Lemma}{lem:side}%
Let $P\in\mathrm{CBB}(\kappa)$ be compact, with $3\le\dim P=N<\infty$,
$\Delta=\operatorname{diam}P<1/4$, and $F=\partial P$. Let $B\colon I\to F$
be a unit-speed minimizing geodesic in the intrinsic metric of the boundary,
defined on a compact interval $I$, and let $Y$ be a point in the same component.
Set $r(t)=d_F(B(t),Y)$ and suppose that $\max_I r<1/2$. Assume that the
intrinsic tangent cone of the boundary at $B(t)$ belongs to $\mathrm{CBB}(0)$
for every $t$ in the interior of $I$. Then, in the sense of distributions,
\begin{equation}\label{eq:2}
                  (\operatorname{md}_\kappa r)''\le \cs r=1-\kappa\operatorname{md}_\kappa r.
\end{equation}
\end{lem}

\begin{proof}[Proof of the \hyperlink{th:main.2}{Theorem} from the Main Lemma]
We argue by induction on the dimension. The base case is the fact that
the nonempty boundary of a two-dimensional Alexandrov space of curvature
$\ge1$ is a circle of length $\le2\pi$
(see~\cite[Lemmas 4.2 and 6.20 and the proof of the latter]{DK},
\cite[3.3.5]{Psc}).

Let $F=\partial P$ and $p\in F$. By Petrunin's theorem~\cite[Theorem 1.2]{Pq}
(see also~\cite[Theorem 6.10]{DK}) and the formula for the length of a path in a cone,
$$
 T_pF\cong\partial(T_pP)\cong\operatorname{Cone}(\partial\Sigma_pP),
$$
where each boundary carries its intrinsic metric. The base of the cone is
connected by~\cite[Lemma 6.20]{DK} and has curvature $\ge1$ by induction.
Its diameter is at most $\pi$. For $\dim P=3$ this follows from the base case,
and for $\dim P>3$ from the diameter theorem~\cite[8.44]{AKP}
(see also~\cite[6.6]{DK}). Thus $T_pF\in\CBB(0)$
by the cone theorem~\cite[11.6]{AKP}.

The intrinsic metric of the boundary is locally bi-Lipschitz equivalent to
the induced metric~\cite[\S\,4.1, property 4]{Psc}, so each boundary component
is complete and locally compact. By the local criterion and the globalization
theorem~\cite[8.30, 8.31]{AKP}, it remains to verify~\eqref{eq:2} when
$Y$ and $B(I)$ lie in a sufficiently small neighborhood of an arbitrary point
$p\in F$. Replace $P$ by a small compact convex neighborhood of
$p$~\cite[7.1.2]{Psc}. Near $p$ this leaves both the boundary and its intrinsic
metric unchanged, so~\eqref{eq:2} follows from the \hyperlink{lem:side.2}{Main Lemma}.
\end{proof}

\section{Contact and the initial chord}\label{sec:2}

We turn to the proof of the \hyperlink{lem:side.2}{Main Lemma}. Starting
with the last step of the argument outlined above, we determine what estimate
at a point of contact will suffice.

In all three cases we can use the coarse comparison with curvature $-1$. Set
$$
 \bar C_l=l\coth l,\qquad \bar S_l=l/\sinh l,\qquad
 \bar C_0=\bar S_0=1,\qquad \Lambda=1/\bar S_\Delta .
$$
By the generalized Liberman lemma~\cite[Theorem 1.1]{Pq}, the curve $B$
is a quasigeodesic in $P$. Thus $H(t)=\cosh d(B(t),z)$ satisfies $H''\le
H$~\cite[\S\,5.1]{Psc}. Compose an upper support for $H$ with the increasing
concave function $x\mapsto(\operatorname{arcosh}x)^2$. Its derivative at
$x=\cosh l$ is $2\bar S_l$. For $d(B(t),z)^2$, with $l=d(B(t),z)$, we obtain
an upper support with quadratic coefficient $\bar C_l$ and remainder $o(s^2)$,
as well as a coarser parabolic upper support with coefficient $\cosh\Delta$
and no remainder. When $\kappa=1$, it is essential to retain $\bar C_l$ here.
The coefficient $l\cot l$ applies to the transverse direction.

If $Y=B(t_0)$, then $r(t)=|t-t_0|$ and equality holds in~\eqref{eq:2}.
Henceforth assume that $r_{\min}=\min_I r>0$.

\step{The initial chord}
Set $f=d(\cdot,F)$ and $g=\operatorname{sn}_\kappa f$. Fix an interior
point $O$ and a small number $b>0$. Set
$$
 R_{\rm in}=g(O),\qquad c=\left(\frac{bR_{\rm in}}{4\Lambda}\right)^2,
 \qquad W(t)=2r(t)+b\,d(B(t),O)^2 .
$$
From $B(t)$ follow a chord in $P$ to a point $x$ of the boundary component
$F_Y$ containing $Y$, then continue along the boundary to $Y$. For the time
$\tau$ spent on the chord we add $c\tau$ to the usual time cost.
Minimizing over the duration of the second part of the path gives the cost
\begin{equation}\label{eq:3}
 L(t,\tau,x)=b\,d(B(t),O)^2+\frac{d(B(t),x)^2}{\tau}
                     +(1+c)\tau+2d_F(x,Y).
\end{equation}
For $\tau=0$ we set $L=W(t)$ if $x=B(t)$ and $L=+\infty$ otherwise.
Compare A.\,D.~Milka's straightening of a minimizing geodesic~\cite[Theorem~1]{Mil},
in which the initial point moves.

Let $0<\tau\le b$ and $\ell_0=d(B(t),x)$. If $L\le W$, then $\ell_0^2\le2\tau r(t)$,
so the local bi-Lipschitz equivalence gives, uniformly along $B(I)$,
$$
              \ell_0^2/\tau\le2d_F(B(t),x)\le 2C \ell_0 .
$$
Hence $\ell_0=O(\tau)$ whenever $L\le W$, and $L\ge W-C'\tau$ for all $x$.

For \emph{fixed} $t$ and all sufficiently small $\tau>0$, we have $L>W$
for every $x$. Indeed, as $\ell_0\to0$, we have by~\cite[Lemma 4.9]{DK}
$d_F(B(t),x)\le(1+o(1))\ell_0$, whereas
$\ell_0^2/\tau+(1+c)\tau\ge2\sqrt{1+c}\,\ell_0$. For $\ell_0=0$ the strict inequality is immediate.

\begin{contact}\statementmark{Contact Lemma}{prop:touch}%
Suppose that on $I_0\times[0,\varepsilon]\times F_Y$, where $I_0\subset I$
is a closed interval and $0<\varepsilon\le b$, the function $L(t,\tau,x)-Q(t)$
with $Q$ smooth attains a minimum of zero and is strictly positive whenever
$t\in\partial I_0$ or $\tau=\varepsilon$.
Then at some minimizer with $t=t_\infty$ we have
\begin{equation}\label{eq:4}
       \frac{Q''}2\le\operatorname{ct}_\kappa(Q/2)
                      \left(1-\left(\frac{Q'}2\right)^2\right)+O(b).
\end{equation}
The constant may depend on $r_{\min}$ and the fixed geometry but is
independent of $Q,I_0,\varepsilon$.
\end{contact}
At every minimizer we have $Q=L\le W$ by comparison with $\tau=0$.
Hence $Q/2=r+O(b)$ and $d_F(x,Y)=r+O(b)$.

\begin{proof}[Proof of the \hyperlink{lem:side.2}{Main Lemma} from the Contact Lemma]
Set $w=\operatorname{md}_\kappa(W/2)$. For $r$, and hence for $w$, we have
\begin{equation}\label{eq:5}
 \limsup_{h\downarrow0}\frac{w(t+h)+w(t-h)-2w(t)}h\le0 .
\end{equation}
Indeed, blow up at $B(t)$, marking the points $B(t\pm h)$ and a point on
a minimizing geodesic in the boundary from $B(t)$ to $Y$ at distance $Mh$
from $B(t)$, where $M>1$. From any sequence $h\downarrow0$ we can extract a
subsequence along which all three points converge. In the intrinsic tangent
cone, midpoint comparison bounds the sum of the squared distances from the
third limit point to the first two by $2(M^2+1)$. Taking paths through the
third point gives, for $r$ in~\eqref{eq:5}, the upper bound
$2(\sqrt{M^2+1}-M)$. Let $M$ tend to infinity. For the additional term we use an upper support, then the
Lipschitz continuity of $W$ and the smoothness of the increasing function
$\operatorname{md}_\kappa$.

Let $C_0=\max_I\operatorname{cs}_\kappa r+\delta$, where $\delta>0$.
If $w-C_0t^2/2$ is not concave, its graph dips strictly below a chord
on some subinterval. For an open interval of slopes $a$,
the minimum of $w-C_0t^2/2-at$ is attained in the interior of this subinterval.
Choose one minimizer for each $a$. These points are all distinct
by~\eqref{eq:5}, since two lower supports of different slopes would give a
positive lower bound for the left-hand side.

For each chosen point $t$ take a rational $\varepsilon\in(0,b]$ such that
$L>W$ on the vertical segment $\{t\}\times(0,\varepsilon]$ for all $x$.
At $\tau=\varepsilon$ the strict inequality persists by compactness on an
interval with rational endpoints about $t$. By countability we can find
three arbitrarily close points $t_1<t_2<t_3$ with the same $\varepsilon$
and the same interval. The supporting parabola $q$ at $t_2$ satisfies
$q''=C_0$, and $q<w$ at $t_1,t_3$ by uniqueness of the slope.

On $[t_1,t_3]\times[0,\varepsilon]\times F_Y$ the difference
$\operatorname{md}_\kappa(L/2)-q$ is strictly positive for $t=t_1,t_3$ and
for $\tau=\varepsilon$, and vanishes at $(t_2,0,B(t_2))$. Here we extend
$\operatorname{md}_\kappa$ linearly beyond 1 with positive slope.
Add to $q$ the minimum of this difference, which is $O(b)$ in absolute
value since $L\ge W-C'\tau$. The shifted parabola remains positive for
small $b$ and sufficiently close $t_j$, since $r_{\min}>0$ and the slopes
are bounded. Write it as $\operatorname{md}_\kappa(Q/2)$. The hypotheses
of the \hyperlink{prop:touch.2}{Contact Lemma} hold. By~\eqref{eq:4}, at
the point of contact we have
$$
 C_0=\operatorname{sn}_\kappa(Q/2)\frac{Q''}2+
          \operatorname{cs}_\kappa(Q/2)\left(\frac{Q'}2\right)^2
 \le\operatorname{cs}_\kappa(Q/2)+O(b)
 \le\max_I\operatorname{cs}_\kappa r+O(b).
$$
This is impossible for small $b$. Letting first $b$ and then $\delta$
tend to zero and repeating the argument on subintervals, we obtain~\eqref{eq:2}
by the locality of the distributional inequality and the continuity of the
right-hand side.
\end{proof}

\makeatletter
\renewcommand*{\toclevel@section}{2}
\makeatother
\newcommand{\contacttitle}{Proof of the Contact Lemma}
\par\addvspace{1.5\baselineskip}
\pdfbookmark[1]{Proof of the Contact Lemma}{proof.contact}
{\centering\Large\bfseries\contacttitle\par}
\nobreak\medskip
\noindent
The rest of the paper is devoted to the proof of the
\hyperlink{prop:touch.2}{Contact Lemma}. Recall that $Q$ touches from below
the limiting cost of a path with an initial chord. We seek a point of contact
at which~\eqref{eq:4} holds.

We replace the path by a broken geodesic and minimize the difference between
its action and $Q(t)$, allowing $t$ to vary as well. For $\delta t=1$ the
nonnegativity of the second variation of this difference gives an upper bound
for $Q''(t)$. Our task is to choose a variation of the broken geodesic and
of the traversal times of its segments that yields~\eqref{eq:4} in the limit.

\section{The action on a broken geodesic}\label{sec:3}

Fix $b,\varepsilon,I_0,Q$. The prescribed endpoints of the path are $B(t)$ and $Y$.
All vertices of the broken geodesic $z,x_0,\ldots,x_m$ are free. We penalize
deviations of $z$ from $B(t)$ and of $x_m$ from $Y$ with a large coefficient $K$.

Segment $0$ runs from $z$ to $x_0$ in time $h_0=\tau$, and segment $j\ge1$ runs
from $x_{j-1}$ to $x_j$ in time $h_j$. We call the portion from $x_0$ to $x_m$
the tail. Let $p_j$ denote the velocity of the $j$th segment at either endpoint
in compatible frames. Until we choose the frames, we use only the speed.
Set
$$
 g_i=g(x_i),\quad H_i=K g_i,\quad \rho=d(z,B(t)),\quad
 T=\sum_{j=1}^m h_j,\quad S=\tau+T .
$$
We minimize over $t\in I_0$, the vertices $z,x_i\in P$, and the traversal times
$$
              1/m\le\tau\le\varepsilon,\qquad
              r_{\min}/(4m)\le h_j\le1/m\quad(j\ge1).
$$
The total time $S$ is free. The action is
\begin{equation}\label{eq:6}
\begin{aligned}
 E_\alpha&=\mathcal M-Q(t)+\sqrt m\sum_{j=1}^m h_j^2+\mathcal P_\alpha,\\
 \mathcal M&=K\big(\rho^2+d(x_m,Y)^2\big)+b\,d(O,z)^2+
         \frac{d(z,x_0)^2}{\tau}+(1+c)\tau\\
 &\quad+\sum_{i=0}^{m-1}
      \left(\frac{d(x_i,x_{i+1})^2}{h_{i+1}}+h_{i+1}(1+H_i^2)\right).
\end{aligned}
\end{equation}
The quadratic term favors equal traversal times on the tail.
The perturbation $\mathcal P_\alpha$ is a sum of squared distances from each
free vertex to each of a fixed set of poles, with independent positive
coefficients, plus a linear function $\beta_t t+\sum_{j=0}^m\beta_jh_j$.
The sum of the absolute values of all coefficients is less than $e^{-m}$.
We choose the poles below. The second variation requires an open set
of coefficients.

\step{Compactness}
For $m>1/\varepsilon$, the minimum of~\eqref{eq:6} exists by compactness.
As $K,m\to\infty$, every sequence of minimizers has a subsequence along
which $(t,\tau,x_0)$ converges to a minimizer $(t_\infty,\tau_\infty,x)$
of $L-Q$ and
\begin{equation}\label{eq:7}
\begin{gathered}
  T\longrightarrow d_F(x,Y)=Q(t_\infty)/2+O(b),\\
  K\big(\rho^2+d(x_m,Y)^2\big)+\sum_{i<m}h_{i+1}H_i^2\longrightarrow0 .
\end{gathered}
\end{equation}
Indeed, at a point of contact in~\eqref{eq:3}, set $z=B(t)$,
$x_0=x$, $T=d_F(x,Y)$ and subdivide a minimizing geodesic in the boundary
from $x$ to $Y$ into equal parts. Since $T=r(t)+O(b)$, the traversal times
$T/m$ are admissible for small $b$. If $\tau=0$, take $\tau_m=1/m$.
This gives \mbox{$\limsup\min E_\alpha\le0$}.

Conversely, the kinetic energy is bounded. After linear reparametrization
of the tail over the unit interval, the geodesic interpolants are equicontinuous
and their oscillation on each segment is $O(m^{-1/2})$. Passing to a subsequence,
we obtain a uniform limit. Since $\sum h_{i+1}g_i^2=O(K^{-2})$, the limit lies
in the boundary. Its endpoint is $Y$, and $z$ tends to $B(t_\infty)$.
As $T\to T_\infty$, the Cauchy--Schwarz inequality on each interval of a fixed
partition and lower semicontinuity of length show that the limit inferior
of the kinetic energy of the tail plus the cost of time is at least
$$
                 d_F(x,Y)^2/T_\infty+T_\infty\ge 2d_F(x,Y).
$$
The cost of the chord is lower semicontinuous even at $\tau=0$. Thus we
obtain the lower bound \mbox{$L-Q\ge0$} even after dropping the nonnegative
terms in the second line of~\eqref{eq:7}. Hence all the limiting inequalities
are equalities, proving~\eqref{eq:7}. By the strict inequalities assumed in the
Contact Lemma, $t$ lies in the interior of $I_0$ and $\tau<\varepsilon$ for
large $K,m$. Moreover, \mbox{$r_{\min}/2<T<3/4$}.

We first refine the mesh with $K$ fixed and sufficiently large, then let
$K$ tend to infinity. We write $o_m(1)$ for a term that vanishes in the
first limit and $o(1)$ for a term that vanishes in the iterated limit. A diagonal argument shows
that~\eqref{eq:7} also holds in this order. The constants in $O_K$ may
depend on the fixed contact data.

\section{Regularity of the vertices and depth}\label{sec:4}

\step{Poles} Let $\log_x y$ denote the vector in $T_xP$ of length $d(x,y)$
in the direction of a chosen minimizing geodesic from $x$ to $y$.
For $x=y$ take the zero vector. The inner product of two vectors in the cone is
the product of their lengths times the cosine of the angle between them. Choose a set of
$\delta$-separated poles in $P$ whose cardinality exceeds the maximum
number of $\delta/\Lambda$-separated points in a ball of radius $\Delta$
in $\mathbb R^{N-1}$. A dimension argument gives such a set for some $\delta$.
In any tangent cone, hinge comparison gives
\begin{equation}\label{eq:8}
 d(X,Y')\le\Lambda|\log_x X-\log_x Y'|,\qquad
 d(X,y)^2\le d(x,y)^2-2\langle \log_x y,\log_x X\rangle+C d(x,X)^2 .
\end{equation}
At a minimizer, fix all but one vertex. Replace $g^2$, if present, by
$\operatorname{sn}_\kappa^2 d(\cdot,q)$ for any nearest boundary point $q$.
The function $s\mapsto\operatorname{sn}_\kappa^2\sqrt s$ is smooth with
positive derivative on $[0,\Delta^2]$. Absorbing this derivative into the
weight of the corresponding term, we obtain from~\eqref{eq:8} and minimality
\begin{equation}\label{eq:9}
 \sum_j a_j\langle v_j,u\rangle\le0
 \quad\text{for all }u\in T_xP,\qquad a_j>0,\quad v_j=\log_x y_j .
\end{equation}
Here the logarithms can be chosen arbitrarily. We first consider directions
realized by geodesics and then use their density. The sum in~\eqref{eq:9}
includes all terms depending on the vertex in question, in particular the
term for each pole.

Denote the left-hand side of~\eqref{eq:9} by $\mathcal B(u)$. For $v=v_i\ne0$
choose a polar vector $v^*$ with $|v^*|\le |v|$ by~\cite[Lemma 1.3.9]{Psc}.
Since $\langle v^*,u\rangle\ge-\langle v,u\rangle$ for all $u$, we have
$$
                    0\ge \mathcal B(v^*)\ge -\mathcal B(v)\ge0 .
$$
All weights are positive, so equality holds term by term in the middle
inequality. In particular, $\langle v^*,v\rangle=-|v|^2$. Thus $v^*$ is
opposite to $v$. By the cone splitting theorem~\mbox{\cite[16.22--24]{AKP}},
all $v_i$ lie in the Euclidean factor of the cone. By~\eqref{eq:8} the
logarithms of the poles are $\delta/\Lambda$-separated, so this factor
has dimension $N$ and the logarithms span it. Thus all free vertices are
regular interior points. We now have equality in~\eqref{eq:9}, and varying
one logarithm at a time proves its uniqueness.

For each squared distance in the sum and for $g^2$ when present, the
first-order upper estimate with remainder $O_m(|u|^2)$ is in fact two-sided
at a fixed minimizer. Indeed, the gaps between the upper supports and the
functions are nonnegative, and their sum with positive weights is $O_m(|u|^2)$ by equilibrium and minimality. This also proves
uniqueness of the linear term for $g^2$.

\step{Sharp upper support} At a regular interior point set
$$
 n_x=-\operatorname{cs}_\kappa(f(x))\frac{\log_x q}{f(x)}
$$
where $q$ is a nearest boundary point. At $z$ and $x_m$ any such choice
will do. In particular, $|n_x|^2<2$ and $g$ is $2$-Lipschitz. By Petrunin's
theorem~\cite[3.3.1]{Psc}, along unit-speed minimizing geodesics in the
interior we have $g''\le-\kappa g$. A minimizing geodesic starting at
an interior point stays in the interior except possibly at its other endpoint.
Indeed, if it meets the boundary at an intermediate point, reflecting the
initial arc into the other copy in the double gives a second minimizing
geodesic with the same final arc. It is still minimizing because the folding
map is nonexpanding. This contradicts nonbranching in the double~\cite[6.7]{DK},
\cite[8.37]{AKP}. The nearest point $q$ gives an upper bound for the initial
derivative. Thus for $u=\log_x X$ we have
\begin{equation}\label{eq:10}
 \begin{aligned}
 g(X)&\le g(x)\cosh|u|+
          \frac{\sinh |u|}{|u|}\langle n_x,u\rangle,\\
 g(X)^2&\le g(x)^2+2g(x)\langle n_x,u\rangle+
             \langle n_x,u\rangle^2-\kappa g(x)^2|u|^2+O(|u|^3).
 \end{aligned}
\end{equation}
The first line uses $g''\le g$. The second follows from the sharp upper support
in terms of $\operatorname{cs}_\kappa,\operatorname{sn}_\kappa$.

\step{Discrete equations} Choose frames that identify the initial and final
velocities of each segment. We refine this choice below.
On the segment from $x_i$ to $x_{i+1}$ we abbreviate the index $i+1$ to $+$
and write $h=h_{i+1}$. Let $r_j$ be half the gradient of the pole terms at
vertex $j$, with index $*$ referring to $z$. Then $\sum_j|r_j|=O(e^{-m})$ and
\begin{equation}\label{eq:11}
 \begin{aligned}
 p_0&=-K\log_z B(t)-b\log_z O+r_*,\\
 p_+-p_i&=hK H_i n_i+r_i,\qquad n_i=n_{x_i},\\
 p_m&=K\log_{x_m}Y-r_m .
 \end{aligned}
\end{equation}
Summing the second equation in~\eqref{eq:11} backwards from the last vertex and
applying the Cauchy--Schwarz inequality, we obtain from~\eqref{eq:7}
$$
 \frac{\max_i |p_i|}{K}\le d(x_m,Y)
       +\left(2\sum_{i<m} h_{i+1} H_i^2\right)^{1/2}
       +O(e^{-m}/K)=o(1).
$$
In particular, $|p_i|\le K$ for sufficiently large $K,m$.

\step{Slopes of the depth function}
Set $v_i=\langle n_i,p_i\rangle$ and $\xi_+=(g_+-g_i)/h$. Using $g''\le g$
and~\eqref{eq:11} with upper supports at both endpoints, we obtain
$$
 v_+-\delta_i\le \xi_+\le v_i+hK^2 g_i |n_i|^2+\langle n_i,r_i\rangle+\delta_i,\qquad
 \delta_i=\tfrac h2 |p_+|^2(g_i+2h|p_+|).
$$
In particular,
\begin{equation}\label{eq:12}
 v_+\le v_i+3K^2 h g_i+O_K(h^2+|r_i|),\qquad
 \sum_{i<m}|\xi_+-v_i|=O_K(1).
\end{equation}
In the first estimate the term with $|n_i|^2$ contributes at most $2K^2hg_i$,
and $2\delta_i\le K^2 h g_i+O_K(h^2)$. For the second estimate, sum
$|\xi_+-v_i|=v_i-\xi_++2(\xi_+-v_i)_+$, bounding the first difference
from above by $v_i-v_++\delta_i$.

\step{Transport} On $\mathbb R^N\times\mathbb R$ introduce the form
$[(x,d),(y,a)]=\langle x,y\rangle-da$. Set
$$
 M_i(x,d)=(d n_i,\langle n_i,x\rangle),\qquad
 L_i=\exp(K h M_i),\qquad \tilde p_i=(p_i,H_i).
$$
The operator $M_i$ is skew-symmetric with respect to this form, so $L_i$
preserves it. From~\eqref{eq:11} and~\eqref{eq:12} we obtain
\begin{equation}\label{eq:13}
 \tilde p_+=L_i\tilde p_i+\epsilon_i,\qquad
 |\epsilon_i|\le C_K(h^2+|r_i|+h|\xi_+-v_i|),\qquad
 \sum_{i<m}|\epsilon_i|=O_K(1/m).
\end{equation}
Thus $\mathcal E_i=|p_i|^2-H_i^2$ differs from $\mathcal E_0$ by $O_K(1/m)$
uniformly.

\step{Freedom to vary the traversal times}
Since $H_j-H_{j-1}=O_K(1/m)$, for $j\ge1$ we have
$$
 \partial_{h_j}E_\alpha=1-|p_j|^2+H_{j-1}^2+2\sqrt m\,h_j+\beta_j
             =1-\mathcal E_0+2\sqrt m\,h_j+O_K(1/m).
$$
On the tail we may decrease the largest traversal time and increase the
smallest by the same amount. Hence $2\sqrt m(h_{\max}-h_{\min})\le O_K(1/m)$.
It follows that $h_j=T/m+O_K(m^{-3/2})$. Since \mbox{$r_{\min}/2<T<3/4$}, the constraints
on all $h_j$, $j\ge1$, are inactive. Setting the derivatives to zero and
using~\eqref{eq:13}, we obtain uniformly in $i$
\begin{equation}\label{eq:et}
                \mathcal E_i=1+O_K(m^{-1/2}).
\end{equation}
The derivative with respect to $\tau$ is $1+c-|p_0|^2+\beta_0$. It is
nonnegative and vanishes if $\tau>1/m$. Hence
\begin{equation}\label{eq:14}
 H_0^2\le c+o_m(1),\qquad H_0^2=c+o_m(1)\quad\text{if }\tau>1/m .
\end{equation}

\step{Positivity of the depth} Set $\gamma=2K$ and $w_i=v_i+\gamma g_i$.
Since $3K^2\le\gamma^2$, we obtain from~\eqref{eq:12} and the upper bound
for $\xi_+$
$$
 w_+\le(1+\gamma h)w_i+O_K(h^2+|r_i|).
$$
Applying~\eqref{eq:10} at $x_m$ with $X=Y$ gives
$w_m\ge(\gamma-K\cosh\Delta)g_m-O(e^{-m})$. Since $\Delta<1/4$, we have
$\gamma=2K>K\cosh\Delta$. Working backwards and summing the errors, we obtain
$w_i\ge-O_K(1/m)$ for all $i$. If $\tau=1/m$, we use the upper support
in~\eqref{eq:10} at $z$ with $X=B(t),O$ and the estimates
$v_0\le\langle n_z,p_0\rangle+O_K(\tau)$, $g(z)=g_0+O_K(\tau)$ on the chord
to obtain
$$
 -\gamma g_0-o_m(1)\le v_0\le
 (K+b)\cosh\Delta\,g_0-bR_{\rm in}/\Lambda+o_m(1).
$$
But~\eqref{eq:14} gives $Kg_0\le bR_{\rm in}/(4\Lambda)+o_m(1)$, and for
sufficiently large $K$ we have
$$
 \gamma+(K+b)\cosh\Delta=2K+(K+b)\cosh\Delta<4K.
$$
This is a contradiction. Thus we may also vary $\tau$ in either direction,
and $K g_0=\sqrt c+o_m(1)$. Finally, $\xi_+\ge v_+-\delta_i$ implies
$(1+\gamma h)g_+\ge g_i-h\,O_K(1/m)$. Hence
\begin{equation}\label{eq:15}
                  \min_i g_i\ge e^{-\gamma T}g_0-O_K(1/m)>0
\end{equation}
for fixed $K$ and large $m$. This is precisely the order of limits needed
when dividing by $H_i$.

\section{Second variation at a minimum}\label{sec:5}

We obtain a quadratic expansion of the total energy at a minimum by varying
the weights of the poles and the coefficients of the linear perturbation.

Let $W_0$ now denote a minimizing configuration. Let $\mathcal L(W')$
denote the vector of coefficients of the parameters $\alpha$ at $W'$
(the squared distances to the poles, $t$, and all the times $h_0,\ldots,h_m$).
We equip the configuration space with the Euclidean product metric.
Consider all closed balls of rational radius centered at points of a
fixed countable dense set. The minimum over the whole space and the minimum over
each of these balls are concave functions of $\alpha$. By Alexandrov's theorem
on twice differentiability~\cite[Theorem 1.1]{ACH}, we can choose $\alpha$
in the open set specified above so that all these functions admit second-order
expansions at this point. Fix any global minimizer $W_0$ for this choice.
All the preceding estimates apply to it.

Let $w$ consist of the logarithms of the displaced vertices based at the
corresponding vertices of $W_0$ and the increments of the scalar variables.
Since the constraints are inactive, the directions realizable at all
sufficiently small lengths are dense in the unit sphere. The logarithms of
the poles span the tangent spaces. By the two-sided expansion in
\S\,\ref{sec:4}, we can therefore take linear combinations of the coordinates
of $\mathcal L(W')-\mathcal L(W_0)$ so that for any choice of logarithms
the resulting vector satisfies
$$
                       F_0(W')=w+O_m(|w|^2).
$$
By differentiability of the minimum value, all global minimizers have the
same value of $\mathcal L$. Thus $W_0$ is isolated. Choose a ball in our
family that contains $W_0$ in its interior but no other minimizer, with
all scalar constraints inactive throughout the ball. On this ball minimize
$E_a=E_\alpha+\langle a,F_0\rangle$.
This amounts to changing the original weights and adding a constant. We have
$$
 V(a)=\min E_a=V(0)-\tfrac12\langle Da,a\rangle+o(|a|^2),\qquad D\ge0 .
$$
As $a\to0$, all minimizers $W_a$ converge to $W_0$. Thus for small $a$ they
lie in the interior of the ball, and all the perturbed pole weights remain
positive. Uniformly for nearby $W'$ and small $a$, we have
\begin{equation}\label{eq:17}
             0\le E_a(W')-V(a)\le C_m d(W',W_a)^2.
\end{equation}
Indeed, in $d(X,Y')^2=\min_p(2d(X,p)^2+2d(Y',p)^2)$ fix the midpoint of
the original segment at $W_a$, including for the pair $B(t),z$. For $g^2$
fix a nearest boundary point. The estimates~\eqref{eq:8} and the upper
support along $B$ give a linear upper bound with a uniform quadratic
remainder. All traversal times are bounded away from zero for fixed $m$.
The vertices of $W_a$ are regular by \S\,\ref{sec:4}, so the sum of the
linear terms vanishes by minimality and the density of realizable directions.
This proves~\eqref{eq:17}.

Substituting $a=s\xi$, $w=sv$ in the upper bound for the minimum and applying
\eqref{eq:17} with $a=0$, we obtain, by passing to the limit and using density,
$$
 -\tfrac12\langle D\xi,\xi\rangle\le C_m|v|^2+\langle\xi,v\rangle
$$
for every $v$. Taking $v=-\xi/(2C_m)$ shows that $D$ is positive definite.
The vector $F_0(W_a)$ is a supergradient of $V$ at $a$, whence
$F_0(W_a)=-Da+o(|a|)$. To see this, bound each coordinate between the difference
quotients at $a$ with steps $\pm\delta |a|$, letting first $a$ and then
$\delta$ tend to zero. From $F_0(W_a)=w_a+O_m(|w_a|^2)$ we obtain first
$|w_a|=O_m(|a|)$ and then $w_a=-Da+o(|a|)$. Take $a=-D^{-1}w$.
By~\eqref{eq:8}, the distance between $W'$ and $W_a$ is at most
$\Lambda|w-w_a|=o(|w|)$. Now~\eqref{eq:17} gives
\begin{equation}\label{eq:18}
 E_\alpha(W')=V(0)+\underbrace{\tfrac12\langle D^{-1}w,w\rangle}_{I_m(w)}
                            +o(|w|^2).
\end{equation}
Here $m$ is fixed. The remainder in~\eqref{eq:18} need not be uniform
as the mesh is refined.

\section{Contribution of a single segment}\label{sec:6}

Set $C_l^\kappa=l\,\operatorname{cs}_\kappa l/\operatorname{sn}_\kappa l$,
$S_l^\kappa=l/\operatorname{sn}_\kappa l$, with the usual values at zero.
When one endpoint moves from a regular point, the model hinge gives the
following refinement of~\eqref{eq:8}. With $l=d(x,y)$ and $u=\log_x X$, we have
\begin{equation}\label{eq:19}
 d(X,y)^2\le l^2-2\langle\log_x y,u\rangle
         + |u|^2+(C_l^\kappa-1)|u_\perp|^2+O(|u|^3),
\end{equation}
where $\perp$ denotes orthogonal projection onto the subspace perpendicular
to the segment. For $l=0$ we take the projection to be the identity.

Write the mixed term in the form~\eqref{eq:18} corresponding to the endpoints
$x,y$ of a segment of traversal time $h$ as $-2\langle u,Rv\rangle/h$.
Then for $v=\log_yY'$ we have
\begin{equation}\label{eq:20}
                  \log_xY'-\log_x y=Rv+o(|v|).
\end{equation}
Indeed, once the second endpoint has moved to $Y'$, the energy increment
due to moving $x$ is, by~\eqref{eq:18},
$-2\langle u,Rv\rangle/h+O_m(|u|^2)+o(|v|^2)$ for $|u|\le|v|$.
By hinge comparison and the equilibrium equations, it is at most
$-2\langle u,\log_xY'-\log_x y\rangle/h+O_m(|u|^2)$.
Take $u=\delta|v|e$ for a finite set of realizable unit directions $e$
whose convex hull contains the origin in its interior. The projections of
the error in~\eqref{eq:20} onto these directions, divided by $|v|$, are
bounded above by $O_m(\delta)+o(1)/\delta$. Their maximum controls the norm.
We pass to the limit first in $v$ and then in $\delta$.

Taking a point on the segment itself in~\eqref{eq:20} and choosing the
logarithms consistently gives $R\log_y x=-\log_x y$. Interchanging the
endpoints gives the adjoint identity. If $x=y$, then $R=\mathrm{Id}$ in
identical frames. Otherwise, compare the hinge with vertex $x$ and endpoints
$y,Y'$ with its model hinge of curvature $\kappa$. The polar coordinate
expression for the model metric and~\eqref{eq:20} give
$$
 |v|^2\le |(Rv)_\parallel|^2+(S_l^\kappa)^{-2}|(Rv)_\perp|^2
$$
for all vectors by taking limits along rays and using density. Thus
\emph{on the transverse subspace} the singular values of $R$ are at least
$S_l^\kappa$. In the longitudinal direction the singular value is one
even when $\kappa=1$.

Using the polar decomposition, choose frames along the broken geodesic
that eliminate the orthogonal factor of each $R$. In these frames, for
segment $j$ with velocity $p_j$ we obtain
$$
 R_j=\mathrm{Id}-(1-S_l^\kappa)\Pi_j+A_j,\qquad
 A_j\ge0,\quad A_jp_j=0.
$$
Here $\Pi_j=\Pi_{p_j}$ is the orthogonal projection onto $p_j^\perp$. All the
calculations~\eqref{eq:11}\textendash{}\eqref{eq:15} hold in these frames.

The argument for~\eqref{eq:20} applied to $z,B(t+s)$ gives
\begin{equation}\label{eq:21}
\begin{gathered}
 \log_z B(t+s)-\log_z B(t)=s w_*+o(|s|),\qquad |w_*|\ge\bar S_\rho,\\
 \frac{Q'(t)-\beta_t}2=-\langle p_0+b\log_z O-r_*,w_*\rangle .
\end{gathered}
\end{equation}
Indeed, the mixed term is $-2K\xi\langle w_*,U_*\rangle$ for increments
$\xi,U_*$ in $t,z$. The lower bound follows from hyperbolic hinge comparison
and $d(B(t+s),B(t))/|s|\to1$. The last identity follows by differentiating
the squared norm and applying~\eqref{eq:11}.

\step{An estimate for the index form} Denote the spatial increments at $z,x_i$ by
$U_*,U_i$, respectively, and the independent time increments by $\sigma_j$.
For segment $j$, denote the increments at the left and right endpoints by
$u_j^-,u_j^+$ and set $\Delta U_j=u_j^+-u_j^-$. With $l=h_j|p_j|$, set
$$
 \mathcal R_j=\frac{(C_l^\kappa-1)(|\Pi_j u_j^-|^2+|\Pi_j u_j^+|^2)
      +2(1-S_l^\kappa)\langle \Pi_j u_j^-,\Pi_j u_j^+\rangle}{h_j}.
$$
By~\eqref{eq:10} and~\eqref{eq:18}\textendash{}\eqref{eq:21}, with
$\ell_i=\langle n_i,U_i\rangle$, $\mu=Q''(t)/2$ and $m_j^\alpha$ denoting
the sum of the pole weights at vertex $j$, we have
\begin{equation}\label{eq:22}
\begin{aligned}
0\le I_m\le{}&
 (K\bar C_\rho-\mu)\xi^2-2K\xi\langle w_*,U_*\rangle
 +(K\bar C_\rho+b\bar C_\Delta)|U_*|^2+K\bar C_\Delta |U_m|^2\\
 &+\sum_{j=0}^m\left\{
 \frac{|\Delta U_j-\sigma_j p_j|^2-2\langle u_j^-,A_j u_j^+\rangle}{h_j}
 +\mathcal R_j\right\}\\
 &+\sum_{i<m} h\left\{K^2\ell_i^2+2K H_i\frac{\sigma_+}{h}\ell_i
                         -\kappa H_i^2|U_i|^2\right\}\\
 &+\sqrt m\sum_{j=1}^m\sigma_j^2+\bar C_\Delta\sum_{j=*,0,\ldots,m}m_j^\alpha|U_j|^2 .
\end{aligned}
\end{equation}
For the diagonal terms in the spatial variables we used~\eqref{eq:19},
\eqref{eq:10} and the coarse endpoint estimates. For nonadjacent vertices
the mixed finite difference vanishes identically. The mixed terms involving
times follow from the first-order expansions with one moving endpoint.
In particular, summing over the two endpoints gives $2h_j\langle
p_j,\Delta U_j\rangle$ for the first variation of the squared length.
Multiplying by the increment of $1/h_j$ gives the cross term in the square
on the second line. For the potential we use $2g_i\ell_i$ in the same way.
It suffices to check the coefficients on realizable directions and then
use continuity of the form~\eqref{eq:18}.

Set $\xi=0$, $\sigma=0$ and take the same vector at every vertex. Then
$\mathcal R_j=2(C_l^\kappa-S_l^\kappa)|\Pi_j U|^2/h_j=O(h_j|p_j|^2|U|^2)$.
Summing~\eqref{eq:22} over an orthonormal basis gives
\begin{equation}\label{eq:23}
                       \sum_j\frac{\operatorname{tr} A_j}{h_j}=O_K(1).
\end{equation}
Thus for fields with $|\Delta U_j|=O_K(h_j)$ on the tail, the terms
involving $A_j$ there contribute at most $o_m(1)$,
since $-2\langle u,Av\rangle\le\langle u-v,A(u-v)\rangle$.
If $|\Delta U_j|=O_K(h_j)$ and the fields themselves are bounded for fixed
$K$, then on the same segments
\begin{equation}\label{eq:24}
 \mathcal R_{i+1}=-\kappa h\,|p_+\wedge U_+|^2+O_K(h^2),
 \qquad |p\wedge U|^2=|p|^2|U|^2-\langle p,U\rangle^2.
\end{equation}
This expansion follows from $C_l^\kappa=1-\kappa l^2/3+O(l^4)$ and
$S_l^\kappa=1+\kappa l^2/6+O(l^4)$. We estimate the initial chord separately.

\section{Choosing the variation of the broken geodesic}\label{sec:7}

For each sufficiently large $K$, choose a subsequence $m\to\infty$ along
which $t\to t_K$, $T\to T_K$, and the scalar quantities in~\eqref{eq:7}
converge. Then let $K\to\infty$ along a sequence such that $t_K\to t_\infty$
and $T_K\to T_\infty$. For each partition we now choose the increments
in~\eqref{eq:22}.

\step{Two squares}
Let $\eta_i$ be the shift in the arrival time at $x_i$, measured from the
start of the chord. Thus $\sigma_0=\eta_0$ and $\sigma_+=\eta_+-\eta_i$.
The total time changes by $\eta_m$. On each segment of the tail, complete
the square in $\ell_i$ on the right of~\eqref{eq:22}. Together with the kinetic term
this gives
$$
 \frac1h\left|\big(\Delta U_{i+1}-\sigma_+p_+,\,
               -hK\ell_i-H_i\sigma_+\big)\right|^2-\frac{H_i^2\sigma_+^2}{h}.
$$
The norm here is Euclidean. The second component inside the norm is
$-\delta(hH_i)$ since $\delta H_i=K\ell_i$.
We may drop the last term in the upper bound.
For $U_i=O_K(1)$ and $\sigma_+=O_K(h)$ the pair inside the norm is
\begin{equation}\label{eq:pair}
          (U_+,0)-L_i(U_i,0)-\sigma_+\tilde p_++O_K(h^2),
\end{equation}
since $L_i(U_i,0)=(U_i,hK\ell_i)+O_K(h^2)$ and $H_+-H_i=O_K(h)$.

We seek a field $\tilde Z_i$ and scalars $\zeta_i$ such that
$(U_i,0)=\tilde Z_i+\zeta_i\tilde p_i$ and $\sigma_+=\zeta_+-\zeta_i$.
Then~\eqref{eq:13} gives
\begin{equation}\label{eq:diff}
 (U_+,0)-L_i(U_i,0)-\sigma_+\tilde p_+
        =\tilde Z_+-L_i\tilde Z_i+\zeta_i\epsilon_i.
\end{equation}
It now suffices to control the increments of $\tilde Z$ after transport.
The successive differences of the $\zeta_i$ determine the shifts in
arrival times up to a common additive constant. We choose this constant
on the initial chord.

\step{The transverse field}
Set $\xi=1$ and $U_*=e=w_*/|w_*|$. Denote the projection of $e$ onto
$p_0^\perp$ by $Z_0$. Thus
$$
 P_0=\langle p_0,e\rangle,\qquad \chi=P_0/|p_0|^2,\qquad Z_0=e-\chi p_0 .
$$
By~\eqref{eq:et} and~\eqref{eq:14}, we have $|p_0|^2=1+c+o_m(1)$.
Measure time from $x_0$. Set $s_i=\sum_{j=1}^i h_j$,
$s_0=0$, $s_m=T$. We use the profile of a transverse Jacobi field
in the model space,
$$
 \theta(s)=\frac{\sn(T-s)}{\sn T},\qquad \theta_i=\theta(s_i),
 \qquad q_i=\theta_+/\theta_i\quad (i<m).
$$
After applying the Lorentz boost to $\tilde Z_i=(Z_i,d_i)$, we leave the
last coordinate unchanged and multiply the spatial component by $q_i$.
In other words,
\begin{equation}\label{eq:26}
 L_i\tilde Z_i=(y_i,d_+),\qquad \tilde Z_+=(q_i y_i,d_+),\qquad d_m=0 .
\end{equation}
We will choose $d_0$ to satisfy the last equality. Then $\tilde Z_m=0$.

\step{Estimates for the field}
After the boost, on $(s_i,s_+]$ set $Z(s)=\theta(s)y_i/\theta_i$ and $d(s)=d_+$.
We differentiate and integrate $\tilde Z=(Z,d)$ on the interiors of the segments.
Let $A(s)=\ct(T-s)$. The function $R=A[\tilde Z,\tilde Z]$ is continuous
across the boosts and tends to zero at the endpoint since $d_m=0$.
The identities $Z'=-AZ$ and $A'=A^2+\kappa$ give
\begin{equation}\label{eq:ric}
              -R'=|Z'|^2-\kappa|Z|^2+A'd^2.
\end{equation}
For $T<3/4$ we have $A'=1/(\sn(T-s))^2\ge1$ and
$|Z'|^2-\kappa|Z|^2\ge c_0|Z'|^2$ for an absolute constant $c_0>0$.
Thus when $Z_0=0$, the condition $d_m=0$ implies $-A(0)d_0^2\ge0$,
so the linear equation for $d_0$ has a unique solution.
Integrating~\eqref{eq:ric}, we obtain
\begin{equation}\label{eq:28}
 \int_0^T\big(|Z'|^2-\kappa(|Z|^2+d^2)\big)\,ds\le\ct(T)|Z_0|^2,
 \qquad \int_0^T (|Z'|^2+d^2)\,ds\le C .
\end{equation}
Moreover, $0\le [\tilde Z,\tilde Z]\le1$ by monotonicity of the form
between boosts and the condition $\tilde Z_m=0$.
In particular, $|d_i|\le |Z_i|$. From $|y_i|\le e^{CKh}|Z_i|$ we obtain
$|Z_i|\le C_K\theta_i$ and $Z'=O_K(1)$.

\step{Arrival times at the vertices}
Set
$$
 \zeta_i=-d_i/H_i,\qquad U_i=Z_i+\zeta_i p_i,\qquad \eta_i=\zeta_i-\chi .
$$
Here we use the positivity of the depth established in~\eqref{eq:15}.
Then $(U_i,0)=\tilde Z_i+\zeta_i\tilde p_i$. At the endpoint, $U_m=0$ and
$\eta_m=-\chi$. On the initial chord, $U_0=e+(\zeta_0-\chi)p_0$, so
$U_0-e-\sigma_0p_0=0$. Since $A_0p_0=0$, we have
$-2\langle e,A_0U_0\rangle\le0$. The transverse components at the two
ends of the chord agree, so
$\mathcal R_0=2(C_l^\kappa-S_l^\kappa)|Z_0|^2/\tau=O(\tau)$
for $l=\tau|p_0|$. Thus the contribution of the chord is bounded above by $O(b)$.

On the tail, $\tilde Z_+-\tilde Z_i=O_K(h)$. By~\eqref{eq:11},~\eqref{eq:15},
and the Lipschitz continuity of $g$, we have $U_i=O_K(1)$ and
$|\Delta U_{i+1}|+|\sigma_+|=O_K(h)$.
By~\eqref{eq:pair}\textendash{}\eqref{eq:diff} and~\eqref{eq:26},
$$
 \left(\frac{\Delta U_{i+1}-\sigma_+p_+}{h},-K\ell_i-H_i\frac{\sigma_+}{h}\right)
 =\left(\frac{(q_i-1)y_i}{h},0\right)+\omega_i,\qquad
 |\omega_i|\le C_K\left(h+\frac{|\epsilon_i|}{h}\right).
$$
By~\eqref{eq:13} and the lower bound on the step size,
$\sum h|\omega_i|^2\le C_K(\sum h^3+m(\sum|\epsilon_i|)^2)=O_K(1/m)$.
In particular, $\sum[\delta(hH_i)]^2/h=o_m(1)$. By Cauchy--Schwarz,
the sum of the squares of the leading terms with weights $h$ is at most
$\int_0^T|Z'|^2\,ds$. The penalty on traversal times contributes $O_K(m^{-1/2})$,
the poles contribute $o_m(1)$, and for $A_j$ we use~\eqref{eq:23}.

\section{Summation}\label{sec:8}

On $(s_i,s_+)$ set $\tilde p=\tilde p_+=(p_+,H_+)$ and
$J=[\tilde p,\tilde Z]$. Then $J'=-AJ-AH_+d$. For the jump in $J$
at each boost,~\eqref{eq:13} gives a bound of $O_K(|\epsilon_i|)$. Before the first boost, $J_0=-H_0d_0$.
Since $A|d|\le |Z'|$, we have
$$
 \sup|J|\le |J_0|+\left(\sum hH_+^2\right)^{1/2}
 \left(\int_0^T |Z'|^2\,ds\right)^{1/2}+O_K(1/m)=O(b)+o(1).
$$
Here we used~\eqref{eq:14},~\eqref{eq:28}, and the estimate $\sum hH_+^2=o(1)$,
which follows from~\eqref{eq:7} and Lipschitz continuity for fixed $K$.

In the curvature terms of~\eqref{eq:22} and~\eqref{eq:24}, replace $H_i U_i$ by
$H_+U_+$ with an error of $O_K(h)$ before multiplication by $h$.
Since $HU=HZ-dp$ and $p\wedge U=p\wedge Z$ at the vertices, these terms sum to
$$
 -\kappa\int_0^T\big(|p\wedge Z|^2+|HZ-dp|^2\big)\,ds+o_m(1).
$$
We may replace the right Riemann sums by integrals since $Z'=O_K(1)$.
Expanding the squares gives
$$
 |p\wedge Z|^2+|HZ-dp|^2
 =[\tilde p,\tilde p](|Z|^2+d^2)+2H^2[\tilde Z,\tilde Z]-J^2-4HdJ.
$$
By~\eqref{eq:et},~\eqref{eq:28}, and the bounds on $J$ and $[\tilde Z,\tilde Z]$,
we may replace the integrand by $|Z|^2+d^2$ with a total error of $O(b)+o(1)$.
Adding the kinetic term and applying~\eqref{eq:28}, we bound the contribution
of the tail from above by
$$
 \ct(T)|Z_0|^2+O(b)+o(1)
 =\ct(T)\left(1-\frac{P_0^2}{|p_0|^2}\right)+O(b)+o(1).
$$

\step{Returning to the point of contact}
By~\eqref{eq:22},
$$
 \frac{Q''(t)}2\le 2K(\bar C_\rho-|w_*|)+
   \ct(T)\left(1-\frac{P_0^2}{|p_0|^2}\right)+O(b)+o(1).
$$
By~\eqref{eq:21}, the first term is at most
$2K\rho\tanh(\rho/2)\le K\rho^2=o(1)$. Since $Q$ is fixed and
$\ct(T)$ is bounded, the same inequality together with $|w_*|\ge\bar S_\rho$
gives $|w_*|\to1$. The last identity in~\eqref{eq:21} yields
$P_0=-Q'(t_\infty)/2+O(b)+o(1)$.
Now $|p_0|^2=1+c+o_m(1)$ and~\eqref{eq:7} give~\eqref{eq:4}.
We needed the dependence on $Q$ only to prove that $\lim|w_*|=1$.
This proves the Contact~Lemma.\hfill$\square$

\par\addvspace{1.4\baselineskip}
\step{Acknowledgment} The author thanks Anton Petrunin
for useful discussions and  support.

\step{Use of AI} The proof presented here grew out of extensive discussions
between the author and ChatGPT (OpenAI). This text was largely drafted using ChatGPT and will be further revised and updated by the author.

\newpage
\pdfbookmark[1]{References}{bib}

\end{document}